\documentclass[11pt,letterpaper]{article}
\usepackage[margin=1in]{geometry}
\usepackage{mathpazo}
\usepackage{amsmath,amssymb,amsthm,mathtools}
\usepackage{microtype}
\usepackage{xcolor}
\usepackage{graphicx}
\definecolor{linkblue}{RGB}{18,60,113}
\usepackage[colorlinks=true,linkcolor=linkblue,citecolor=linkblue,urlcolor=linkblue,
  pdftitle={Fourier Geometry and the Effective Rank of Hankel Matrices},
  pdfauthor={Joshua Iosevich}]{hyperref}
\numberwithin{equation}{section}
\newtheorem{theorem}{Theorem}[section]
\newtheorem{proposition}[theorem]{Proposition}
\newtheorem{lemma}[theorem]{Lemma}
\newtheorem{corollary}[theorem]{Corollary}
\theoremstyle{definition}

\theoremstyle{remark}

\DeclareMathOperator{\Fr}{Fr}
\DeclareMathOperator{\rank}{rank}
\DeclareMathOperator{\Tr}{Tr}
\DeclareMathOperator{\supp}{supp}
\DeclareMathOperator{\diag}{diag}
\DeclareMathOperator{\dist}{dist}
\newcommand{\Z}{\mathbb Z}
\newcommand{\C}{\mathbb C}
\newcommand{\R}{\mathbb R}
\newcommand{\E}{\mathbb E}
\newcommand{\ind}{\mathbf 1}
\newcommand{\op}{\mathrm{op}}
\newcommand{\HH}{\mathcal H}
\newcommand{\F}{\mathcal F}
\newcommand{\ip}[2]{\langle #1,#2\rangle}
\newcommand{\norm}[1]{\lVert #1\rVert}
\newcommand{\lo}{\lambda_{\min}}
\newcommand{\hi}{\lambda_{\max}}
\newcommand{\wh}{\widehat}
\newcommand{\wt}{\widetilde}
\allowdisplaybreaks[1]
\newcommand{\rch}{\rho_{\rm char}}
\title{Fourier Geometry and the Effective Rank of Hankel Matrices}
\author{Joshua Iosevich\\[4pt]
\small School of Mathematics and Statistics\\
\small Rochester Institute of Technology, Rochester, NY, USA\\
\small\href{mailto:joshuaiosevich@gmail.com}
{\texttt{joshuaiosevich@gmail.com}}}

\date{December 2026}

\begin{document}
\setlength{\abovedisplayskip}{8pt plus 2pt minus 3pt}
\setlength{\belowdisplayskip}{8pt plus 2pt minus 3pt}
\maketitle

\begin{abstract}
It has long been understood heuristically that approximate Fourier
sparsity and the approximate low rank structure of Hankel matrices
are intimately linked. Here we ask how closely the Fourier ratio of a
function governs the effective rank of its Hankel matrix. Both
quantities turn up when we minimize the variance of an unbiased
estimator, and if we approximate a function and its Hankel matrix by
the same random trigonometric polynomial, the optimal sampling
distribution stays the same while a quadratic form supplies the exact
correction to the variance.

We find conditions on the Fourier support under which the two ratios
remain comparable regardless of the coefficients, even when the
underlying Vandermonde matrices are exponentially ill-conditioned.
In particular, if $k$ Fourier coefficients of modulus one
live on a Sidon set, then the effective rank is $\sqrt k + O(k^{ - 1/2})$
no matter how the phases are chosen; on $k$ consecutive frequencies,
one may choose the phases so that the effective rank is asymptotic to
$\sqrt{k/2}$. Finally, if we combine one step of Cadzow iteration on
two translates of a signal, the resulting squared error is at most
$1 + 1/N$ times that of the best $r$-term Fourier approximation, where
$N$ is the Hankel matrix size and $r$ is the truncation rank.
\end{abstract}

\section{The dictionary}\label{sec:lift}

 To frame a general use case, consider a time series exactly expressible as the superposition of $r$ complex exponentials. If we sample at equally
spaced points and denote the resulting sequence by $f$, then the
Hankel matrix
\[
 H(f)_{i,j}=f(i+j),\qquad 0\leq i,j\leq N-1,
\]
has rank $r$, provided $r\leq N$, and the frequencies remain distinct after sampling. What becomes of this paradigm when we add many low amplitude sinusoids; may we formulate a more robust dictionary based on a stable version of the notion above?

In a recent paper, Geissler et al.\ \cite{Geissler} studied
Hankel-based methods as potential tools for the analysis of overlapping gravitational wave signals. On synthetic data intended to mimic the future data stream from  space-based gravitational wave detectors, ESPRIT \cite{ESPRIT},
Cadzow iteration \cite{Cadzow}, and iteratively reweighted least squares (IRLS)
achieved performance consistent with Fisher matrix bounds. A similar
idea appears in the development of ALOHA \cite{ALOHA} for MRI. While these algorithms differ in the specifics
of their implementations and applications, they all exploit the
low rank structure of a Hankel matrix arising from frequency domain sparsity.

Suppose we add iid $\mathcal{N}(0,\sigma^{2})$ noise to the Fourier coefficients of a monochromatic signal. Suddenly, our Hankel matrix is inflated to full rank, yet has the complexity of our signal truly changed?

In this paper we ask how much of the dictionary between Fourier sparsity and low rank survives such minor changes to the signal. To this end we replace exact rank and support size with
two tractable and stable proxies, the Fourier ratio
studied by Aldaleh et al.\ \cite{FR} and its analogue for matrices, in
line with the framework developed by Burstein et al.\ \cite{BIN}.
Unless otherwise specified, $N\geq2$, $M=2N-1$, $f:\Z_M\to\C$ and
$\omega=e^{2\pi i/M}$. Our normalization makes the Fourier transform
$\F$ unitary. Thus
\[
 \wh f(u)=\frac1{\sqrt M}\sum_{t=0}^{M-1}f(t)\omega^{-ut},
 \qquad f(t)=\frac1{\sqrt M}\sum_{u\in\Z_M}\wh f(u)\omega^{ut}.
\]
Given a nonzero function
$f$ and a nonzero matrix $A$, we form the same ratio for the Fourier
coefficients and the singular values, respectively.
\begin{equation}\label{eq:ratios}
 \Fr(f) = \frac{\norm{\wh f}_1}{\norm{\wh f}_2},
 \qquad
 \rho(A) = \frac{\norm A_{S_1}}{\norm A_F}
 = \frac{\sum_j\sigma_j(A)}{(\sum_j\sigma_j(A)^2)^{1/2}}.
\end{equation}

We call $\rho$ the effective rank. Applying Cauchy--Schwarz on
the support of each sequence gives
\[
 \Fr(f)^2 \leq |\supp\wh f|, \qquad \rho(A)^2 \leq \rank(A),
\]
with equality when all the nonzero terms of the corresponding
sequence have the same absolute value. Thus $r$ equal nonzero
singular values give an effective rank of $\sqrt r$.

Throughout this paper, $X \lesssim Y$ means that $X \leq CY$ for some
absolute constant $C$, and we write $X \asymp Y$ when both
$X \lesssim Y$ and $Y \lesssim X$ hold, with subscripts indicating any
dependence on parameters.

\subsection{Exact identities}

By Kronecker's theorem, finite rank Hankel operators correspond to
exponential polynomials \cite{Mourrain}, though in our setting the
grid frequencies $u/M$ are fixed ahead of time. For example, taking
$f(t) = a^{t}$ with $0 < a < 1$ and $0 \le t < M$ produces a Hankel matrix of
rank one, just as a single Fourier character does, yet its Fourier
transform
\[
 \wh{f}(u) = \frac{1 - a^{M}}{ \sqrt{M}(1 - a \omega^{ - u})}
\]
is nonzero for every $u$.

For any subset $S \subseteq \Z_{M}$, let $v_{u} = ( \omega^{ju})_{j = 0}^{N - 1}$,
and denote by $V_{S}$ the matrix whose columns are the vectors $v_{u}$
with $u \in S$. We begin by
defining the lifted matrix
\[
 \wt H(f)_{x,y}=f(x+y\bmod M),\qquad x,y\in\Z_M.
\]
Our original $H(f)$ is the upper left $N\times N$ submatrix of
$\wt H(f)$. We have used $M=2N-1$ so that every sample occurs in this
submatrix and no sum of two indices wraps around.

\begin{proposition}\label{prop:lift}
Let $f\ne0$. The singular values of $\wt H(f)$ are $\sqrt M\,|\wh f(u)|$, $u\in\Z_M$.
In particular,
\begin{equation}\label{eq:lift}
 \rho(\wt H(f))=\Fr(f),\qquad
 \norm{H(f)}_{\op}\leq\sqrt M\norm{\wh f}_\infty,\qquad
 \norm{H(f)}_{S_1}\leq\frac{N}{\sqrt M}\norm{\wh f}_1 .
\end{equation}
If $a=(\wh f(u))_{u\in S}$ and $\supp\wh f\subseteq S$, then
\begin{equation}\label{eq:V}
 H(f)=\frac1{\sqrt M} V_S\diag(a)V_S^T.
\end{equation}
In particular, $\rank H(f)\leq|\supp\wh f|$. Equality holds
provided $|\supp\wh f|\leq N$.
\end{proposition}

\begin{proof}
Taking the Fourier transform in both variables and writing
$t = x + y$, we obtain
\begin{align*}
 \frac1M\sum_{x, y \in \Z_M}f(x + y)\omega^{ - ux - vy}
 & = \frac1M\sum_t f(t)\omega^{ - ut}\sum_y\omega^{(u - v)y}\\
 & = \sqrt M\wh f(u)\ind_{\{u = v\}}.
\end{align*}
The singular value identity follows from unitarity and the operator
norm bound follows by restricting to the upper left corner.
By Fourier inversion we may now decompose $H(f)$ in outer product form,
\begin{align*}
 H(f) = \frac1{\sqrt M}\sum_{u \in S}a_u v_u v_u^T.
\end{align*}
Each $v_u v_u^T$ has a single nonzero singular value equal to $N$,
so the triangle inequality gives the last estimate in \eqref{eq:lift}.
Taking $S = \supp\wh f$ gives the rank bound. If $|S| \le N$, the first
$|S|$ rows of $V_{S}$ form an invertible Vandermonde matrix and
\eqref{eq:V} gives equality.
\end{proof}

For $\wt{H}(f)$ the effective rank is exactly the Fourier ratio.
For which functions $f$ does the projection $\wt{H}(f)\mapsto H(f)$ preserve it?

Move a point mass from the first sample to the middle one. The
translates $\delta_{0}$ and $\delta_{N - 1}$ agree in every Fourier
magnitude. The single nonzero entry of $H(\delta_{0})$ occupies
the upper left corner. In $H(\delta_{N - 1})$ the point mass fills
the main anti-diagonal, giving the matrix $J$ which reverses the
order of the coordinates. We obtain
\[
 \Fr(\delta_{0}) = \Fr(\delta_{N - 1}) = \sqrt{M}, \qquad
 \rho(H(\delta_{0})) = 1, \qquad \rho(H(\delta_{N - 1})) = \sqrt{N} .
\]
The Fourier magnitudes cannot distinguish these two signals. What
information about $ f $ have we lost in discarding the phases?

As we will show below, for suitable frequency sets the
two ratios remain comparable no matter what phases we take, and in
certain cases we can even quantify how close they are.

\section{A bridge between notions of complexity}\label{sec:prob}

Many quantities have been proposed as proxies for rank, so one may
fairly ask why we focus on $ \rho $. The reason we take it up here is
that both the Fourier ratio and the effective rank come out of the
same optimization problem: minimizing the variance of an unbiased
estimator built by sampling a single basis term at a time (see
\cite{FR,DKM,ATOMO} for related sampling arguments).

\subsection{The unbiasedness constraint}

Let $ (\HH, \langle \cdot , \cdot \rangle) $ be a finite dimensional
complex inner product space equipped with an orthonormal basis
$ \{e_{i}\}_{i = 1}^{d} $, and consider a nonzero vector $ x = \sum_{i} c_{i} e_{i} $.
Given probabilities $p_{i}$ and weights $w_{i}$, we take a single-term
random estimator $Z = w_{k} e_{k}$ with $\mathbb P(k = i) = p_{i}$, and average
$\ell$ independent copies $Z_{1}, \ldots, Z_{\ell}$ of $Z$ to form
\[
 \wt{Z} = \frac1\ell\sum_{j = 1}^{\ell}Z_{j}.
\]
The unbiasedness condition $ \E Z = x$ reads
$\sum_{i} p_{i} w_{i} e_{i} = \sum_{i} c_{i} e_{i}$, which upon equating coordinates
gives $p_{i} w_{i} = c_{i}$ for every $i$. Setting aside the indices where
$c_{i} = 0$ for the moment, specifying the probabilities therefore fixes
every weight (with $p_{i} > 0$ required whenever $c_{i} \ne 0$).

Because $Z_{1}, \ldots, Z_\ell$ are independent, all cross terms drop
out of the mean squared error of $\wt{Z}$, so minimizing the variance
comes down to minimizing the second moment $\E\norm{Z}^{2}$:
\begin{align*}
 \E\norm{\wt Z - x}^2
 & = \frac1\ell\left(\E\norm Z^2 - \norm x^2\right),\\
 \E\norm Z^2& = \sum_i p_i|w_i|^2 = \sum_i\frac{|c_i|^2}{p_i}.
\end{align*}

\subsection{Lagrange multiplier optimization}

Incorporating the constraint $\sum_i p_i = 1$, we introduce the
Lagrangian
\[
 \mathcal L(p, \lambda) = \sum_i\frac{|c_i|^2}{p_i}
        + \lambda\left(\sum_i p_i - 1\right).
\]
Differentiating with respect to $p_i$ yields the stationarity
condition
\[
 \frac{\partial\mathcal L}{\partial p_i}
 = - \frac{|c_i|^2}{p_i^2} + \lambda = 0,
\]
so that $p_i = |c_i|/\sqrt\lambda$. Since the probabilities sum to
one, we must have $\sqrt\lambda = \norm c_1$, which leads to the
optimal sampling law and weights
\begin{equation}\label{eq:law}
 p_i^* = \frac{|c_i|}{\norm c_1}, \qquad
 w_i^* = \frac{c_i}{|c_i|}\norm c_1 .
\end{equation}
One can verify directly that this is indeed the unique minimizer:
for any probability distribution $ p $ that is strictly positive on
$ \supp c $, simply expanding the square gives
\begin{equation}\label{eq:excess}
 \sum_{p_{i} > 0} \frac{|c_{i}|^{2}}{p_{i}} - \norm{c}_{1}^{2}
 = \norm{c}_{1}^{2}\sum_{p_{i} > 0} \frac{(p_{i} - p_{i}^{*})^{2}}{p_{i}}.
\end{equation}
Beyond confirming uniqueness, \eqref{eq:excess} measures the exact
variance penalty incurred by using a suboptimal distribution. By Jensen's
inequality, replacing a random weight by its conditional mean given
the index can only decrease the second moment.

At the optimum, using orthogonality, we obtain
\begin{equation}\label{eq:general}
 \frac{\E\norm{\wt Z-x}^2}{\norm x^2}
 =\frac1\ell\left(\frac{\norm c_1^2}{\norm c_2^2}-1\right).
\end{equation}
Precisely where did we use orthogonality? Linear independence
sufficed to deduce $p_iw_i=c_i$, and all we used to compute the
second moment was that the basis vectors have norm one. We needed
orthogonality to replace $\norm x$ by $\norm c_2$ in the last line.

\subsection{Interpretation}

In particular, this perspective unites random low rank approximation
via the singular value decomposition with random trigonometric
polynomial approximation as performed in \cite{FR}. For instance,
if we express the singular value decomposition of a matrix $A$ of
rank $r$ in outer product form, we have
\[
 A = \sum_{j = 1}^r\sigma_j u_j v_j^* .
\]
The matrices $u_jv_j^*$ are orthonormal in their span with respect to
$\ip{X}{Y}_F = \Tr(X^*Y)$, since
$\ip{u_iv_i^*}{u_jv_j^*}_F = (u_i^*u_j)(v_j^*v_i) = \delta_{ij}$.

Applying \eqref{eq:general} first to the Fourier expansion of $f$
and then to this expansion of $A$ gives the minimum relative mean
squared errors
\begin{equation}\label{eq:twoerrors}
 \frac{\Fr(f)^2-1}{\ell}\qquad\text{and}\qquad
 \frac{\rho(A)^2-1}{\ell},
\end{equation}
respectively.\footnote{In either case the squared
ratio is $1/\sum_{i}(p_{i}^{*})^{2}$, the exponential of the R\'enyi entropy
of order two. See Lopes \cite{Lopes} for the squared ratio as a measure
of sparsity and Roy and Vetterli \cite{Roy} for the use of Shannon
entropy to quantify effective rank.}

So far we have chosen the singular vectors in advance. Could we do better by allowing the rank one matrices
themselves to vary? For any random matrix $Z$ of rank at most one
with $ \E Z = A$,
\begin{equation}\label{eq:free}
 \norm{A}_{S_{1}} \le \E \norm{Z}_{S_{1}} = \E \norm{Z}_{F}
 \le \left( \E \norm{Z}_{F}^{2}\right)^{1/2}.
\end{equation}
Sampling the singular vectors as above gives equality throughout.

\subsection{The probabilistic argument in the case of a frame}

Suppose now that $x = \sum_{i} c_{i} h_{i}$, where the frame elements have
common norm $B > 0$ and $G_{ij} = \ip{h_{i}}{h_{j}}$. Fix this expansion
and take $Z = w_{i} h_{i}$ with probability $p_{i}$, where $p_{i}w_{i} = c_{i}$.
The only change in the second moment is a factor of $B^{2}$. Thus $p_{i}^{*} = |c_{i}|/ \norm{c}_{1}$ is still the unique
minimizer and, since $ \norm{x}^{2} = c^{*}Gc$,
\begin{equation}\label{eq:framevar}
 \min_{p}\E\norm{\wt{Z} - x}^{2}
 = \frac1\ell\left(B^{2}\norm{c}_{1}^{2} - c^{*}Gc\right).
\end{equation}
For a redundant frame we may also minimize $B^{2}\norm{c}_{1}^{2}$ over
all expansions of $x$, since each unbiased choice of weights and
probabilities gives one such expansion with $c_{i} = p_{i}w_{i}$.

\section{The frame for Hankel matrices}\label{sec:gram}

Suppose we have already approximated $f$ by a random trigonometric
polynomial. Why not form the Hankel matrix of this polynomial?
We would have a sum of $\ell$ rank one matrices, each of which
is itself Hankel. What does this cost us in variance?

Since we can read off $f$ from the anti-diagonals of $H(f)$, the
images of the Fourier characters form a basis of the Hankel space,
\begin{align*}
 h_u=v_uv_u^T,\qquad (h_u)_{i,j}=\omega^{u(i+j)},\qquad u\in\Z_M.
\end{align*}
The damped exponential in Section~\ref{sec:lift} gives a rank one
Hankel matrix which requires all $M$ of these characters.

The coefficients in this basis are simply the Fourier
coefficients of $f$ scaled by $M^{-1/2}$. Since $\norm{h_u}_F=N$,
the generalized Fourier ratio for this expansion is
\begin{equation}\label{eq:char}
 \rch(H(f))=\frac{N\norm{\wh f}_1}{\sqrt M\,\norm{H(f)}_F}.
\end{equation}

\begin{proposition}\label{prop:sample}
Let $a = \wh{f}$, $f\ne0$, and let $U$ take the value $u$ with probability
$|a_{u}|/\norm{a}_{1}$ on $\supp a$. Put
\begin{align*}
 X(t) = \frac{\norm{a}_{1}}{\sqrt{M}}\frac{a_{U}}{|a_{U}|}\omega^{Ut},
 \qquad f_\ell = \frac1\ell\sum_{j = 1}^\ell X_{j},
\end{align*}
where the $X_{j}$ are independent copies of $X$. Then $\E f_\ell = f$,
$\rank H(f_\ell) \le \ell$, and
\begin{align}
 \frac{\E\norm{f_\ell - f}_{2}^{2}}{\norm{f}_{2}^{2}}
   & = \frac{\Fr(f)^{2} - 1}{\ell}, \notag\\
 \frac{\E\norm{H(f_\ell) - H(f)}_{F}^{2}}{\norm{H(f)}_{F}^{2}}
   & = \frac{\rch(H(f))^{2} - 1}{\ell}.\label{eq:sampling}
\end{align}
Both errors are minimal among averages of $\ell$ independent copies
of an unbiased random multiple of a single Fourier character.
\end{proposition}

\begin{proof}
For \emph{any} multiple $Y$ of a single character,
\begin{align*}
 \norm{H(Y)}_F^2=N^2|Y(0)|^2=\frac{N^2}{M}\norm Y_2^2.
\end{align*}
Since $H$ is injective, we have the same unbiasedness constraint
and have simply multiplied the second moment by $N^2/M$.
By \eqref{eq:law} the minimum is now
$N^2\norm a_1^2/M$, giving \eqref{eq:sampling} by \eqref{eq:twoerrors}
and \eqref{eq:framevar}. Each draw contributes at most one to the rank.
\end{proof}

For some realization of $f_\ell$ the sum of the two relative
squared errors is at most the sum of the right sides of \eqref{eq:sampling}.

\subsection{Quantifying the deviation from orthogonality}

How far are two Hankel characters from being orthogonal?
Writing $D_{n}(t) = \sum_{x = 0}^{n - 1}\omega^{xt}$, we obtain
\begin{align*}
 \ip{h_{u}}{h_{v}}_{F}
 & = \sum_{i, j = 0}^{N - 1}\omega^{(v - u)(i + j)}
 = \left(\sum_{i = 0}^{N - 1}\omega^{(v - u)i}\right)^{2}
 = D_{N}(v - u)^{2}.
\end{align*}
Thus the Gram matrices of the vectors $v_{u}$ and of the matrices
$h_{u}$, respectively, are
\begin{equation}\label{eq:grams}
 g_{S} = V_{S}^{*}V_{S} = (D_{N}(v - u))_{u, v \in S}, \qquad
 G_{S} = g_{S}\circ g_{S} = (D_{N}(v - u)^{2})_{u, v \in S}.
\end{equation}
Here $\circ$ denotes entrywise multiplication. Notice that we
get $D_{N}(v - u)^{2}$, which need not be real.

Write $\mathcal A(S) = \{f\ne0:\supp\wh{f} \subseteq S\}$.
For $f \in \mathcal A(S)$ and $a = \wh{f}|_{S}$, expanding in this basis
gives
\begin{equation}\label{eq:quadratic}
 M\norm{H(f)}_F^2=a^*G_Sa.
\end{equation}
On the other hand, $f(t)$ occurs $m_t$ times in $H(f)$, where
\begin{equation}\label{eq:weights}
 m_t=\min(t+1,M-t),\qquad
 \norm{H(f)}_F^2=\sum_{t=0}^{M-1}m_t|f(t)|^2.
\end{equation}
Comparing \eqref{eq:quadratic} and \eqref{eq:weights} on the full
grid gives $ G_{\mathbb{Z}_{M}} = \F \diag(Mm_{t}) \F^{*} $. The optimal frame bounds
are therefore $ M $ and $ MN $.

What error have we made if we treat the Hankel characters as
orthogonal? Subtracting the diagonal contribution gives
\begin{align}
 Q(f)& = M \norm{H(f)}_{F}^{2} - N^{2} \norm{f}_{2}^{2}
 = \sum_{t}(Mm_{t} - N^{2})|f(t)|^{2}\notag\\
 & = \sum_{d \ne 0}D_{N}(d)^{2}\sum_{u} \overline{ \widehat{f}(u)} \widehat{f}(u + d).
 \label{eq:Q}
\end{align}
The last equality follows by grouping the off-diagonal terms according
to their differences. In particular, $ Q(f) $ may have either sign.

The quadratic form $Q(f)$ occurs in the sampling problem in a
particularly simple way. Substituting \eqref{eq:Q} in
\eqref{eq:framevar} we get
\begin{equation}\label{eq:correction}
 \E\norm{H(f_\ell)-H(f)}_F^2
 =\frac{N^2}{M}\E\norm{f_\ell-f}_2^2-\frac{Q(f)}{M\ell}.
\end{equation}
The off-diagonal terms of the Gram matrix give exactly the correction
to the variance one would have obtained by treating the Hankel
characters as orthogonal.

For the two point masses in Section~\ref{sec:lift} we obtain
\[
\begin{array}{c|cccc}
 f&\Fr(f)&\rch(H(f))&\rho(H(f))&Q(f)\\ \hline
 \delta_0&\sqrt M&N&1&M-N^2\\
 \delta_{N-1}&\sqrt M&\sqrt N&\sqrt N&MN-N^2 .
\end{array}
\]
Thus if we sample Hankel characters, the rank one matrix costs
$N+1$ times as many draws as the full rank matrix to attain the same
relative mean squared error, up to rounding. Indeed,
$(N^2-1)/(N-1)=N+1$.

\subsection{What does the quadratic form measure?}

Put $a = \wh f\ne0$ and define
\[
 q(f) = \frac{Q(f)}{N^2\norm a_2^2}, \qquad
 b(f) = \frac{\sqrt M\,\norm{H(f)}_{S_1}}{N\norm a_1}.
\]
Putting our identities together gives
\begin{equation}\label{eq:master}
 \boxed{\displaystyle
 \frac{\rho(H(f))}{\Fr(f)}
 = \frac{\rho(H(f))}{\rch(H(f))}
  \frac{\rch(H(f))}{\Fr(f)}
 = \frac{b(f)}{\sqrt{1 + q(f)}}.}
\end{equation}
Here $b(f)\leq1$ by \eqref{eq:lift}. By \eqref{eq:free} and
Proposition~\ref{prop:sample}, $b(f)^2$ is the ratio of the least
second moment attainable by an arbitrary unbiased rank one draw
to that attainable using the Hankel characters. Thus $Q(f)$ tells
us exactly how the variance changes when we apply the Hankel map.
To compare with the optimal rank one approximation in the sampling
problem we must also estimate the nuclear norm.

Suppose we are given the absolute values of the Fourier
coefficients. Can we choose the phases so as to get equality in
the triangle inequality in \eqref{eq:lift}?

\begin{proposition}\label{prop:center}
Let $b_u\geq0$, $u\in S$, be given, with at least one $b_u>0$.
Put $a_u=b_u\omega^{-u(N-1)}$ on $S$ and $a_u=0$ elsewhere.
Then $f=\F^{-1}a$ satisfies
\begin{equation}\label{eq:center}
 H(f)J=\frac1{\sqrt M}V_S\diag(b)V_S^*,\qquad
 \sqrt{\frac NM}\Fr(f)\leq\rho(H(f))=\rch(H(f))\leq\Fr(f).
\end{equation}
If in addition $b_{u} = 1$ on $S$ and $|S| \le N$, then
\begin{align*}
 \sqrt{M}\,\sigma_{j}(H(f)) = \lambda_{j}(g_{S}), \qquad 1 \le j \le |S|,
\end{align*}
where we order the eigenvalues from largest to smallest.
\end{proposition}

\begin{proof}
Why the factor $\omega^{ - u(N - 1)}$? Reversing the columns gives
\begin{align*}
 (H(f)J)_{i, j} = f(i + N - 1 - j)
 = \frac1{\sqrt{M}}\sum_{u \in S}b_{u}\omega^{u(i - j)}.
\end{align*}
This gives the first identity in \eqref{eq:center}. Since $H(f)J$
is positive semidefinite and $J$ is unitary,
\begin{align*}
 \norm{H(f)}_{S_{1}} = \Tr(H(f)J) = \frac N{\sqrt{M}}\norm{b}_{1}.
\end{align*}
Moreover
\[
 M\norm{H(f)}_{F}^{2} = \sum_{u, v \in S}b_{u} b_{v}|D_{N}(v - u)|^{2}
 \ge N^{2}\norm{b}_{2}^{2}.
\]
Together with \eqref{eq:weights} this gives the two inequalities.
For $b_{u} = 1$, $V_{S}V_{S}^{*}$ and $V_{S}^{*}V_{S}$ have the same nonzero eigenvalues.
\end{proof}

In particular, translating the inverse Fourier transform of any
nonnegative sequence so that the origin moves to $N - 1$ makes
sampling the Hankel characters optimal among \emph{all} unbiased
rank one draws. No condition whatsoever has been imposed on the
frequency support.

\section{The geometry of the Fourier support}\label{sec:geometry}

Suppose $|\wh{f}| = \ind_{S}$, where $S \subseteq \Z_{M}$ has $k\geq1$
elements. Whatever we do with the phases, $\Fr(f) = \sqrt{k}$.
How far below $\sqrt{k}$ can the effective rank fall?

For $d \in \Z_{M}$ put $r_{S}(d) = |\{(u, v) \in S^{2}:v - u = d\}|$.
In particular, $r_{S}(0) = k$. Taking absolute values in
\eqref{eq:Q} gives $|q(f)|\leq W(S)$, where
\begin{equation}\label{eq:count}
 W(S)=\frac1{kN^2}\sum_{d\ne0}r_S(d)|D_N(d)|^2
     =\frac1k\norm{\frac{g_S}{N}-I}_F^2.
\end{equation}
Have we lost anything by taking absolute values? For the phases in
Proposition~\ref{prop:center}, namely
$\wh f_S(u)=\omega^{-u(N-1)}\ind_S(u)$, we have $b(f_S)=1$ and
\begin{equation}\label{eq:locations}
 W(S)=q(f_S)=\max_{|\wh f|=\ind_S}q(f)
     =\frac{k}{\rho(H(f_S))^2}-1.
\end{equation}
This likewise controls information loss when we apply the triangle inequality to the nuclear norm.
\begin{theorem}\label{thm:geometry}
For every nonempty $ S \subseteq \mathbb{Z}_{M} $,
\begin{equation}\label{eq:uniform}
 \left(1 - \frac1{\sqrt2}\right)W(S)
 \le \max_{| \widehat{f}| = \ind_{S}}
 \left(1 - \frac{ \rho(H(f))}{ \Fr(f)}\right)
 \le \frac52 W(S).
\end{equation}
Thus along any sequence of such sets, $ \rho(H(f))/ \Fr(f) $ tends
to one uniformly in the phases if and only if $ W(S) $ tends to zero.
\end{theorem}

\begin{lemma}\label{lem:deficit}
Let $ A $ be a complex matrix with normalized columns and let $ D = \diag(a) $. Then
\begin{align*}
 0 \le \norm{a}_{1} - \norm{ADA^{T}}_{S_{1}}
 \le 2 \norm{a}_{\infty} \norm{A^{*}A - I}_{F}^{2}.
\end{align*}
\end{lemma}

\begin{proof}
The first inequality is immediate. Write $ A = UB $ with $ B = (A^{*}A)^{1/2} $
and $ U $ the partial isometry in the polar decomposition of $ A $.
Since $ U^{*}U $ projects onto the range of $ B $, we have $ U^{*}A = B $
even when $ A $ has more columns than rows. Thus
$ U^{*}ADA^{T} \overline U = BDB^{T} $. As $ U $ is a contraction, testing
$ BDB^{T} $ against a diagonal unitary gives
\begin{align*}
 \norm{ADA^{T}}_{S_{1}}
 & \ge \sum_{u}\left|\sum_{v} a_{v} B_{uv}^{2}\right|\\
 & \ge \sum_{v}|a_{v}|\left(B_{vv}^{2} - \sum_{u \ne v}|B_{uv}|^{2}\right)
 = \norm{a}_{1} - 2\sum_{v}|a_{v}|\sum_{u \ne v}|B_{uv}|^{2},
\end{align*}
since $ \sum_{u}|B_{uv}|^{2} = (A^{*}A)_{vv} = 1 $. Now
$\sum_{u \ne v}|B_{uv}|^{2} \le \norm{B - I}_{F}^{2} \le \norm{A^{*}A - I}_{F}^{2}$
by $|\sqrt{x} - 1| \le |x - 1|$ for $x\geq0$.
\end{proof}

\begin{proof}[Proof of Theorem~\ref{thm:geometry}]
By Plancherel,
\begin{equation}\label{eq:planch}
 \sum_{d\ne0}|D_N(d)|^2=MN-N^2=N^2-N.
\end{equation}
Since $r_S(d)\leq k$, we have $W(S)\leq 1-1/N$. Thus $f_S$ gives
the lower bound by \eqref{eq:locations} and
$1-(1+w)^{-1/2}\geq(1-1/\sqrt2)w$ for $0\leq w\leq1$.

For $a=\wh f$ supported in $S$, \eqref{eq:Q} and
Lemma~\ref{lem:deficit} with $A=V_S/\sqrt N$, $D=\diag(a|_S)$ give
\begin{align}
 |Q(f)|&\leq kN^2W(S)\norm a_\infty^2,\label{eq:qdiff}\\
 0\leq\norm a_1-\frac{\sqrt M}{N}\norm{H(f)}_{S_1}
 &\leq 2kW(S)\norm a_\infty.\label{eq:deficit}
\end{align}
For $|a|=\ind_S$ this says $|q(f)|\leq W(S)$ and $1-b(f)\leq2W(S)$.
Since $\rank H(f)\leq k$, we have $\rho(H(f))\leq\sqrt k$.
Using \eqref{eq:master} we obtain
\begin{align*}
 0\leq1-\frac{\rho(H(f))}{\sqrt k}
 &\leq1-\frac{b(f)}{\sqrt{1+W(S)}}
 \leq 1-b(f)+\tfrac12 W(S)\leq\tfrac52 W(S).\qedhere
\end{align*}
\end{proof}

\begin{corollary}\label{thm:flat}
For arbitrary $a=\wh f\ne0$ supported in $S$, put
$\theta=kW(S)\norm a_\infty^2/\norm a_2^2$. If $\theta\leq1/2$, then
\[
 \left|\frac{\rho(H(f))}{\Fr(f)}-1\right|\leq3\theta.
\]
\end{corollary}
\begin{proof}
As above $|q(f)|\leq\theta$ and $1-b(f)\leq2\theta$, since
$\norm a_2^2\leq\norm a_1\norm a_\infty$. Thus
\begin{align*}
 1-3\theta\leq\frac{1-2\theta}{\sqrt{1+\theta}}
 \leq\frac{\rho(H(f))}{\Fr(f)}
 \leq\frac1{\sqrt{1-\theta}}\leq1+3\theta.\qedhere
\end{align*}
\end{proof}

\subsection{Which differences matter?}

Does $W(\{0,d\})=|D_N(d)|^2/N^2$ decrease as we separate the
two frequencies? Put $s=\dist_M(d,0)$ for $d\ne0$. Since $N=(M+1)/2$,
\begin{equation}\label{eq:parity}
 |D_N(d)|=\frac{|\sin(\pi Ns/M)|}{\sin(\pi s/M)}
 =\begin{cases}
 \displaystyle\frac1{2\cos(\pi s/(2M))},&s\text{ even},\\[6pt]
 \displaystyle\frac1{2\sin(\pi s/(2M))},&s\text{ odd}.
 \end{cases}
\end{equation}
Thus $|D_{N}(d)| < 1/\sqrt2$ for even $s$ and $|D_{N}(d)| > M/(\pi s)$
for odd $s$. Take $N\geq4$ and let $f_{d} = f_{\{0, d\}}$ as in
\eqref{eq:locations}, so that
\[
 \frac{\rho(H(f_{d}))}{\Fr(f_{d})}
 = \left(1 + \frac{|D_{N}(d)|^{2}}{N^{2}}\right)^{ - 1/2}.
\]
Moving the second frequency from $2$ to $3$ increases
$W$ by a factor of order $N^{2}$. The ratio tends to one for $d = 2$
and to $(1 + 4/(9\pi^{2}))^{ - 1/2}$ for $d = 3$.

What if $Q(f)$ vanishes? Multiply the Fourier coefficient of $f_{d}$
at $d$ by $i$. For the resulting function $g_d$ the cross term is
purely imaginary before taking real parts, so $Q(g_d)=0$. Yet $\rho(H(g_d))^2=2-W(\{0,d\})$.
Indeed, $\sqrt M\,H(g_d)J=V\diag(1,i)V^*$ with $V=V_{\{0,d\}}$.
Factoring $V=UR$ with $U^*U=I$, we see that the product of the two
nonzero singular values of $\sqrt M\,H(g_d)J$ equals
$|\det R|^2=\det(V^*V)=N^2-|D_N(d)|^2$; since their squares sum to
$2N^2$, the stated formula follows.

\subsection{Sidon sets and consecutive frequencies}

Let $R(S)=\max_{d\ne0}r_S(d)$. From \eqref{eq:planch} we get
$kW(S)\leq(1-1/N)R(S)$, which allows us to replace $kW(S)$ with
$R(S)$ in Corollary~\ref{thm:flat}. In particular, for a Sidon set
$S$ each nonzero difference appears at most once, so $W(S)\leq1/k$.
Contrast this with $k$ consecutive frequencies, $I=\{0,\ldots,k-1\}$
for $2\leq k\leq N$, where the difference $1$ already occurs $k-1$
times and more generally $r_I(\pm d)=(k-d)_+$ for $1\leq d\leq N-1$.
Using \eqref{eq:planch} together with the estimate
$|D_N(d)|\leq1/\sin(\pi d/M)\leq N/d$, we find
\begin{align*}
 1-\frac1N-W(I)
 &=\frac2{N^2}\sum_{d=1}^{N-1}\min\{d/k,1\}|D_N(d)|^2\\
 &\lesssim\frac1k\sum_{d=1}^{k-1}\frac1d+
 \sum_{d=k}^\infty\frac1{d^2}\lesssim\frac{\log k}{k}.
\end{align*}
In either case we have Fourier ratio $\sqrt k$ and rank $k$ (for
$|S|=k\leq N$), yet \eqref{eq:locations} gives
\begin{align*}
 \rho(H(f_S))&=\sqrt k\big(1+O(1/k)\big) &&\text{for $S$ Sidon},\\
 \rho(H(f_I))&=\sqrt{k/2}\big(1+O((\log k)/k)\big)
 &&\text{for consecutive frequencies}.
\end{align*}
Simply rearranging the frequencies therefore takes us near both
endpoints of \eqref{eq:center}. Moreover, when $S$ is Sidon,
Theorem~\ref{thm:geometry} shows that the first asymptotic holds
independently of the choice of phases. Can we improve
the error? Take $S=\{2^j:0\leq j<k\}$ with $M>2^k$. The highest
power of two dividing $2^{j} - 2^{i}$, $j > i$, determines $i$, and the
distinct integer differences remain distinct modulo $M$. Thus $S$
is Sidon, yet the pair $1, 2$ alone gives
$W(S)\geq2|D_{N}(1)|^{2}/(kN^{2})\gtrsim1/k$ by \eqref{eq:parity}.
Thus $1 - \rho(H(f_{S}))/\sqrt{k} \asymp 1/k$.

\subsection{Dissociated sets}

A set $S$ is dissociated if $\sum_{u \in S}\epsilon_{u} u = 0$ with
$\epsilon_{u} \in \{ - 1, 0, 1\}$ implies that every $\epsilon_{u}$ is zero.
How often can a difference occur now?

For $d\ne0$ draw an edge from $u$ to $u + d$ if both belong to $S$.
Disjoint edges give a forbidden relation. Each vertex has at most
one incoming and one outgoing edge, so at most two edges occur
unless they form a triangle, as in $\{1, 4, 7\} \subseteq \Z_{9}$.
Thus $W(S)\leq3/k$ and again $\rho(H(f))=\sqrt k+O(k^{-1/2})$
for equal magnitudes. Four consecutive distinct frequencies give
a forbidden relation, so for arbitrary coefficients we have
$\rho(H(f))\asymp\Fr(f)$ by Theorem~\ref{thm:comparison} below
when $M\geq5$. The case $M=3$ is immediate.
\subsection{Individual singular values}

The average squared deviation of the eigenvalues of $g_{S}/N$
from one is precisely $W(S)$. How much does the smallest of these
eigenvalues matter?

The conditioning of Vandermonde matrices is central to Moitra's
analysis of super-resolution \cite{Moitra}. The smallest nonzero
singular value of a Hankel matrix plays a similar role in the analysis
of MUSIC by Liao and Fannjiang \cite{LF}.

Write $|\wh{f}|_{(j)}$ for the $j$th largest Fourier magnitude
on $S$, counting zeros.

\begin{proposition}\label{prop:linear}
If $|S| \le N$ and $f \in \mathcal A(S)$, then for $1 \le j \le |S|$,
\begin{equation}\label{eq:sandwich}
 \frac{\lo(g_{S})}{\sqrt{M}}|\wh{f}|_{(j)}
 \le \sigma_{j}(H(f)) \le
 \frac{\hi(g_{S})}{\sqrt{M}}|\wh{f}|_{(j)}.
\end{equation}
Consequently,
\begin{equation}\label{eq:ratio-comp}
 \frac{\lo(g_{S})}{\sqrt{\hi(G_{S})}}\Fr(f)
 \le \rho(H(f)) \le
 \frac{N}{\sqrt{\lo(G_{S})}}\Fr(f).
\end{equation}
The upper bound in \eqref{eq:ratio-comp} holds for sets of any size.
\end{proposition}

\begin{proof}
Apply $\sigma_{j}(AXB) \le \norm{A}_{\op}\norm{B}_{\op}\sigma_{j}(X)$
to \eqref{eq:V} and to
\begin{align*}
 \diag(a) = \sqrt M\,V_S^ + H(f)(V_S^ + )^T, \qquad
 V_S^ + = (V_S^*V_S)^{ - 1}V_S^*.
\end{align*}
This gives \eqref{eq:sandwich} since $\norm{V_S}_{\op}^2 = \hi(g_S)$
and $\norm{V_S^ + }_{\op}^2 = 1/\lo(g_S)$. For \eqref{eq:ratio-comp},
sum the lower estimates in \eqref{eq:sandwich}, use \eqref{eq:lift}
for the upper estimate and apply \eqref{eq:quadratic} to the
denominator.
\end{proof}

Both constants in \eqref{eq:sandwich} are best possible for
each $S$. Indeed, put $b_u = 1$ in Proposition~\ref{prop:center}.
The same example gives equality on the right at $j = 1$ and on the
left at $j = |S|$.

\subsection{Comparing the sums of the singular values}

In proving the lower bound in \eqref{eq:ratio-comp}, we estimated
every singular value from below and added the estimates. If the columns
of $V_S$ are dependent, this argument gives us nothing. We can instead
estimate the sum directly.

\begin{lemma}\label{lem:dual}
For every nonempty $S$ and $f\in\mathcal A(S)$, with $a=\wh f|_S$,
\begin{equation}\label{eq:dual}
 \norm{H(f)}_{S_1}\geq
 \frac{\norm{G_Sa}_1}{\sqrt M\,\hi(g_S)}
 \geq\frac{\norm{G_Sa}_1}{M\sqrt M}.
\end{equation}
\end{lemma}

\begin{proof}
For $\norm{b}_\infty\leq1$ form $B = V_{S}\diag(b)V_{S}^{T}$. Then
$\norm{B}_{\op} \le \hi(g_{S}) \le M$, since $V_{S}$ is a submatrix of the
unnormalized Fourier matrix. On the other hand,
$\ip{B}{H(f)}_{F} = b^{*}G_{S}a/\sqrt{M}$. Choose the phases of $ b $ to make
this $ \norm{G_{S}a}_{1}/ \sqrt{M} $ and use duality.
\end{proof}

Put $ T_{S} = N^{ - 2}G_{S} - I $ and let $ P_{S} $ be its entrywise absolute value.

Thus $ W(S) $ is the average row sum of $ P_{S} $. For arbitrary
coefficients a single row may matter a great deal. Even if some
rows contain nearly all the mass in \eqref{eq:planch}, we can
sometimes bound every row sum of $ P_{S}^{2} $ away from one.

\begin{theorem}\label{thm:comparison}
Let $ 1 \le L < M $ be an integer. Suppose that every block of $ L + 1 $
consecutive frequencies in $ \mathbb{Z}_{M} $ contains
at least one frequency outside $ S $. Then for every $ f \in \mathcal A(S) $,
\[
 \rho(H(f)) \asymp _{L} \Fr(f).
\]
\end{theorem}

\begin{proof}
We may assume $S \ne \varnothing$ and $L \geq 1$. Put
$\epsilon = (\pi^{4} L^{2})^{ - 1}$.

Write $P = P_{\Z_{M}}$, so $P_{S}$ is its restriction to $S \times S$.
By \eqref{eq:planch}, every row of $P$ sums to $1 - 1/N$. We claim that
\begin{equation}\label{eq:twostep}
 \norm{P_{S}^{2}}_{1\to1}\leq1 - \epsilon.
\end{equation}
It suffices by symmetry to estimate row sums.

Take $u \in S$ and let $v\notin S$ have least cyclic distance
$d$ from $u$. Clearly $d \le L$. If $d$ is odd, then by
\eqref{eq:parity} the entry $P_{uv}$ is at least $1/(\pi^{2} L^{2})$.
We have lost this much in the row sum on restricting to $S$. Multiplying
by $P_S$ a second time can only decrease the row sum.

If $d$ is even, go one step from $u$ towards $v$ along a shortest path,
and call the resulting frequency $w$. By minimality $w \in S$.
Both $1$ and $d - 1$ are odd, so
\[
 P_{uw}P_{wv} \geq \frac1{\pi^2}\frac1{\pi^2(d - 1)^2} \geq \epsilon.
\]
This term occurs in the $u$th row sum of $P^2$ and is missing from that
of $P_S^2$. This proves \eqref{eq:twostep}.

Put $T = T_S$. Since $|(T^2)_{uv}| \leq (P_S^2)_{uv}$, we get
$\norm{T^2}_{1\to1}\leq1 - \epsilon$. As $T$ is Hermitian, every eigenvalue
of $T$ has absolute value at most $\sqrt{1 - \epsilon}$. Hence
\[
 \tfrac12\epsilon I\preceq I + T\preceq 2I.
\]
For the nuclear norm we need a corresponding estimate on $\ell^{1}$.
Indeed,
\[
 \epsilon\norm{a}_{1} \le \norm{(I - T^{2})a}_{1}
 \le \norm{I - T}_{1\to1}\norm{(I + T)a}_{1}
 \leq2\norm{(I + T)a}_{1}.
\]
Since $I + T = G_{S}/N^{2}$ and $N/M > 1/2$, combining \eqref{eq:quadratic},
Lemma~\ref{lem:dual}, and \eqref{eq:lift} yields
\[
 \frac{\epsilon}{4\sqrt2}\Fr(f) \le \rho(H(f))
 \le \sqrt{2/\epsilon}\,\Fr(f).\qedhere
\]
\end{proof}

\subsection{An ill-conditioned Vandermonde matrix}

Note that when $3\mid M$ and $M > 3$, removing every third
frequency still leaves $V_{S}$ with more columns than rows. It is
natural to ask what happens if we also drop every index strictly
past the midpoint of the grid.

\begin{proposition}\label{prop:ill}
For $ N \ge 3 $, put $ n = N - 1 $ and let
\[
 S_{N} = \{j:0 \le j \le n, \ 3\nmid j\} \subseteq \mathbb{Z}_{2N - 1}.
\]
Then the columns of $ V_{S_{N}} $ are linearly independent, yet
\[
 \frac{\lambda_{\min}(g_{S_{N}})}{N} \le 
 16n\left(\cos \frac{\pi}{12}\right)^{2n}.
\]
Even so, we still have
\[
 \rho(H(f)) \asymp \Fr(f) \asymp \rch(H(f))
\]
uniformly over all $ f \in \mathcal A(S_{N}) $.
\end{proposition}

\begin{proof}
Linear independence of the columns follows directly from
the Vandermonde determinant. To bound $ \lambda_{\min}(g_{S_{N}}) $ from above, we
look for a polynomial supported on $ S_{N} $ that stays small along the
upper semicircle containing $ 1, \omega, \ldots, \omega^{N - 1} $. Taking
the difference of two rotations of $ (1 + z)^{n} $ separated by an angle
of $ 2\pi/3 $ kills every third power; choosing the rotations so that
both peaks fall on the lower semicircle, we set
\[
 P(z) = (1 + e^{i\pi/6}z)^{n} - (1 + e^{5i\pi/6}z)^{n}
 = \sum_{j \in S_{N}}c_{j}z^{j}.
\]
Along the upper semicircle both $ 1 + e^{i\pi/6}z $ and
$ 1 + e^{5i\pi/6}z $ have modulus at most $ 2\cos(\pi/12) $, while at
$ z = e^{ - i\pi/6} $ the first base has modulus two and the second has
modulus one. It follows that
\begin{align*}
 \norm{V_{S_{N}}c}_{2}^{2}
 & = \sum_{x = 0}^{N - 1}|P( \omega^{x})|^{2} \leq 4N\,4^{n}\cos^{2n}(\pi/12),\\
 2^{n} - 1& \le |P(e^{ - i\pi/6})| \le \norm{c}_{1} \le \sqrt{n}\, \norm{c}_{2}.
\end{align*}
Taking the ratio yields the stated bound on $ \lambda_{\min}(g_{S_{N}})/N $ (since
$ 2^{n} - 1 \ge 2^{n - 1} $ for $ n \geq 2 $). Moreover, $ S_{N} $ contains no three
consecutive frequencies, so Theorem~\ref{thm:comparison} applies with
$ L = 2 $; the upper and lower bounds on $ I + T $ established in its proof
then imply $ \rch(H(f)) \asymp \Fr(f) $ via \eqref{eq:quadratic} and
\eqref{eq:char}.
\end{proof}

Applying Proposition~\ref{prop:center} on $ S_{N} $ with
$ b_{u} = 1 $ and noting that $ \lambda_{\max}(g_{S_{N}}) \ge N $, we obtain
\[
 \kappa_{2}(V_{S_{N}}) \ge \frac{\sec^{n}(\pi/12)}{4 \sqrt{n}}, \qquad
 \rho(H(f)) = \rch(H(f)) \ge \sqrt{ \frac{N|S_{N}|}{M}} \asymp \sqrt{N}.
\]
The smallest nonzero singular value of $ H(f) $ is exponentially small
relative to $ N/ \sqrt{M} $, yet sampling the Hankel characters is optimal
among all unbiased rank one draws.

\section{An application to Cadzow iteration}\label{sec:cadzow}

Suppose we decide to approximate our time series by retaining the
first $r$ singular values of its Hankel matrix. We could just as
well have retained the $r$ largest Fourier coefficients of the time
series itself. How do the errors compare?

Let $ P_{r} $ denote a best approximation of rank at most $ r $ in Frobenius
norm, obtained by retaining the first $ r $ singular values \cite{EY}.
Write $ P_{\HH} $ for the orthogonal projection onto the Hankel matrices.
For $ Y = H(y) $, one step of Cadzow iteration \cite{Cadzow} gives
\[
 H(C_{r}(y)) = P_{\HH}P_{r}Y, \qquad
 C_{r}(y)(t) = \frac1{m_{t}}\sum_{i + j = t}(P_{r}Y)_{i, j}.
\]
Thus Cadzow iteration measures the error with the weights in
\eqref{eq:weights}. See Wang et al.\ \cite{FastCadzow} for a gradient
approach to the discrepancy between the two errors.

In what follows we take $ 1 \le r \le N $. Denote the decreasing
rearrangement of all $ M $ Fourier magnitudes by $ | \widehat{f}|_{(j)} $.
Let $ f_{r} $ be obtained by retaining the $ r $ largest Fourier coefficients
of $ f $ in absolute value and put $ e_{r} = f - f_{r} $. We may break ties
arbitrarily. Since $\rank H(f_r)\leq r$, we have
\begin{align}
 \norm{H(C_r(f)-f)}_F^2
 &\leq\norm{P_rH(f)-H(f)}_F^2\notag\\
 &\leq\norm{H(e_r)}_F^2
 =\frac{N^2}{M}\norm{e_r}_2^2+\frac{Q(e_r)}M .
 \label{eq:step}
\end{align}
The first inequality follows by orthogonal projection and the
second by the optimality of the truncated singular value decomposition.
Notice that to estimate $Q(e_r)$ by \eqref{eq:qdiff} we need only
count differences of \emph{discarded} frequencies. The retained
frequencies can be arranged in any manner whatsoever.

\subsection{Two translates of the signal}

We would like to remove the weights on the left of \eqref{eq:step}.
For instance, an error at the first sample costs us $1/N$ as much
as the same error at the middle sample. Our example of the two
point masses suggests a rather simple remedy. Move the first sample
to the middle and do the calculation a second time.

For $h = N - 1$, write $(T_h f)(t) = f(t - h)$ with the subtraction taken
modulo $M$. Put
\[
 z_1 = C_r(f), \qquad z_2 = T_{ - h}C_r(T_h f), \qquad
 w_1(t) = m_t, \qquad w_2(t) = m_{t + h\bmod M}.
\]
Our approximation is
\begin{equation}\label{eq:combine}
 \wt C_r(f)(t) =
 \frac{w_1(t)z_1(t) + w_2(t)z_2(t)}{w_1(t) + w_2(t)} .
\end{equation}

\begin{theorem}\label{thm:cadzow}
For any signal $f:\Z_{2N - 1} \to \C$ and truncation rank $1 \leq r \leq N$,
the two translates give the estimate
\begin{equation}\label{eq:twoshifts}
 \norm{\wt C_r(f) - f}_2^2
 \leq \left(1 + \frac1N\right)
       \sum_{j > r}|\wh f|_{(j)}^2 .
\end{equation}
For $f\ne0$ this gives the following relative error bound in
terms of the Fourier ratio.
\[
 \frac{\norm{\wt C_r(f) - f}_2}{\norm f_2}
 \leq \sqrt{1 + \frac1N}\,\frac{\Fr(f)}{2\sqrt r}.
\]
\end{theorem}

\begin{proof}
Translation changes only the phases of the Fourier coefficients.
Thus $T_h f_r$ approximates $T_h f$ with residual $T_h e_r$ using
the same frequencies, even in the event of a tie. Applying
\eqref{eq:step} to each signal and undoing the shift in the second
sum gives
\[
 \sum_t w_i(t)|z_i(t) - f(t)|^2 \leq
 \sum_t w_i(t)|e_r(t)|^2, \qquad i = 1, 2.
\]
By \eqref{eq:weights},
\begin{equation}\label{eq:balance}
 w_1(t)+w_2(t)=
 \begin{cases}
 N+1,&0\leq t\leq N-1,\\
 N,&N\leq t\leq 2N-2 .
 \end{cases}
\end{equation}
Thus by convexity of the squared absolute value,
\begin{align*}
 N\norm{\wt C_r(f)-f}_2^2
 &\leq\sum_{i=1}^2\sum_t w_i(t)|z_i(t)-f(t)|^2\\
 &\leq\sum_t(w_1(t)+w_2(t))|e_r(t)|^2
 \leq(N+1)\norm{e_r}_2^2.
\end{align*}
This proves \eqref{eq:twoshifts} by Plancherel.
For the last assertion put $s=\sum_{j\leq r}|\wh f|_{(j)}$. Then
\[
 \sum_{j>r}|\wh f|_{(j)}^2
 \leq\frac{s}{r}(\norm{\wh f}_1-s)
 \leq\frac{\norm{\wh f}_1^2}{4r}.\qedhere
\]
\end{proof}

We have used the same $r$ frequencies to estimate both errors
without having to identify any of them in either truncation.

The small variation left in \eqref{eq:balance} also has a description
in terms of our quadratic form. For every $g$,
\[
 Q(g)+Q(T_hg)=
 M\sum_{t=0}^{N-1}|g(t)|^2-N\norm g_2^2 .
\]
Each quadratic form can be of order $N^2\norm g_2^2$ in absolute
value. Their sum has absolute value at most $N\norm g_2^2$.

\subsection{What if we only observe a perturbation of the signal?}

If we apply Theorem~\ref{thm:cadzow} to $y=f+\eta$, we get the
Fourier tail of $y$. Can we keep the Fourier tail of $f$?

\begin{corollary}\label{cor:noise}
With the same notation, for arbitrary $\eta$,
\[
 \norm{ \wt{C}_{r}(f + \eta) - f}_{2}
 \le \sqrt{1 + \frac1N}\, \norm{f - f_{r}}_{2} +
 4 \sqrt{ \frac{Mr}{N}}\, \norm{ \wh\eta}_{\infty} .
\]
\end{corollary}

\begin{proof}
Write $A = H(f)$, $Z = H(\eta)$, $B = P_{r}(A + Z)$ and $D = H(f_{r})$.
Put $d = \norm{B - A}_{F}$ and $e = \norm{D - A}_{F}$.
Expanding $ \norm{A + Z - B}_{F}^{2} \le \norm{A + Z - D}_{F}^{2}$ gives
\[
 d^{2} - e^{2} \leq 2\Re\ip{Z}{B - D}_{F}
 \leq 2 \norm{Z}_{\op} \norm{B - D}_{S_{1}}
 \leq 2 \sqrt{2r} \norm{Z}_{\op}(d + e),
\]
since $ \rank(B - D) \leq 2r$. Hence $d \le e + 2\sqrt{2r}\norm{Z}_{\op}$.
Projecting onto the Hankel matrices and using \eqref{eq:lift} gives
\begin{align*}
 \norm{H(C_r(y) - f)}_F
 \leq \norm{H(e_r)}_F + 2\sqrt{2rM}\norm{\wh\eta}_\infty.
\end{align*}
Translation preserves the noise term. By the triangle inequality
in $\R^2$ and \eqref{eq:balance}, as in Theorem~\ref{thm:cadzow},
\begin{align*}
 \sqrt N\norm{\wt C_r(y)-f}_2
 \leq \sqrt{N+1}\norm{e_r}_2+4\sqrt{rM}\norm{\wh\eta}_\infty .
 \qedhere
\end{align*}
\end{proof}

Averaging along anti-diagonals can increase rank. What we have
estimated is the error in the time series itself.

To return to our original question, suppose $|\supp\wh f|\leq r$
and $|\wh\eta|$ is constant. Then $\norm\eta_2=\sqrt M\norm{\wh\eta}_\infty$, so
\begin{align*}
 \norm{\wt C_r(f+\eta)-f}_2\leq4\sqrt{r/N}\,\norm\eta_2.
\end{align*}
In fact, take $\eta = c\delta_{N - 1}$. We have added $cJ$ to $H(f)$,
making it of full rank for all but finitely many $c$, since
$\det(H(f) + cJ)$ has leading coefficient $\det J\ne0$. For $r$
small compared with $N$ we can remove most of this error without
knowing a single one of the original frequencies.
\clearpage
\begingroup
\setlength{\intextsep}{8pt plus 1pt minus 1pt}
\setlength{\abovecaptionskip}{5pt}
\section{Numerical experiments}\label{sec:experiments}

\subsection{Moving the frequencies and changing the phases}

How much of the geometry of the Fourier support can we still see if we
choose the phases at random? Suppose $|\wh{f}| = \ind_{S}$, $|S| = k \le N$,
and write $x(f) = \rho(H(f))/\Fr(f) = \rho(H(f))/\sqrt{k}$. Theorem~\ref{thm:geometry}
compares the largest loss $1 - x(f)$ with $W(S)$. For the centered
phases we even have $q(f)=W(S)$ and $b(f)=1$. If we choose the phases independently and uniformly on the unit circle,
then $\E q(f)=0$ by \eqref{eq:Q}, whatever the set $S$.

Take $N=2050$ and $S_d=\{0,d,\ldots,11d\}$. For $d=1,2,3$ we have
$R(S_d)=11$ and $\sum_v r_{S_d}(v)^2=1156$. Averaging over $192$
choices of the phases gives
\[
\begin{array}{c|ccc}
 d & 1 & 2 & 3\\ \hline
 W(S_d) & 0.8390 & 6.54\cdot10^{-7} & 0.0932\\
 \text{Mean of }1-x(f) & 0.2983 & 1.64\cdot10^{-7} & 0.0238
\end{array}
\]
Why do we lose so much more by taking a step of three than a step of
two? All the nonzero differences in $S_2$ are even and small in
absolute value. By \eqref{eq:parity} the difference $3$ alone contributes
more to $W(S_3)$ than all the differences in $S_2$ combined.

\begin{figure}[!ht]
\centering\small
\includegraphics[width=.93\linewidth]{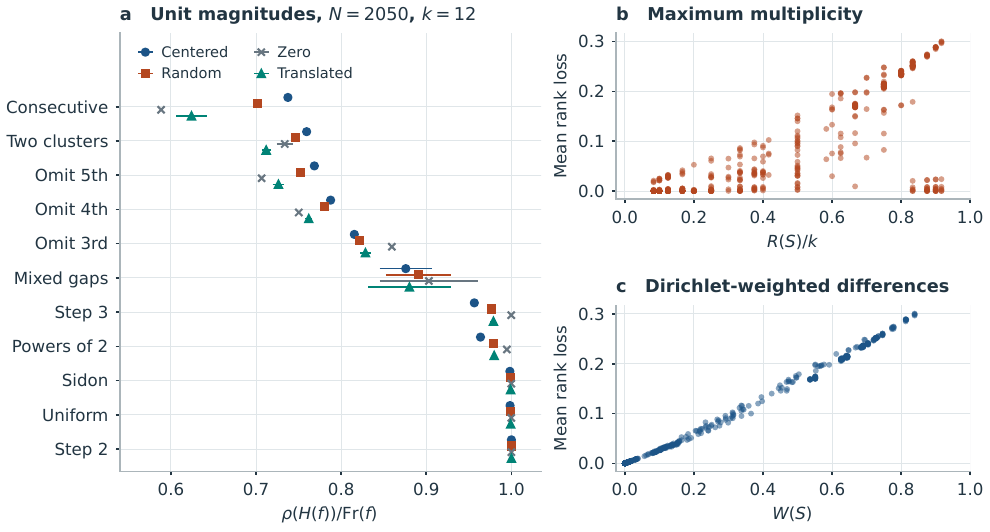}
\caption{In (a) we also took $64$ random translates of the signal with
$\wh f=\ind_S$. In (b) and (c) each point gives the mean loss for one
support under independent phases. Throughout this section the bars give
pointwise $95\%$ Student intervals. For random supports in (a) we used
the means on $24$ supports per family.}
\label{fig:num-geometry}
\end{figure}

What accounts for the loss on $S_1$? The sample means of $q(f)$,
$b(f)$ and $x(f)$ were $-0.0006$, $0.7000$ and $0.7017$.
Thus almost all the loss in the mean came from the nuclear norm.
For the centered phases all of it came from the denominator in
\eqref{eq:master}.

We used $645$ supports in all, with $(N,k)$ equal to $(129,6)$,
$(129,8)$, $(521,8)$, $(521,10)$, $(2050,10)$ or $(2050,12)$.
Leaving out one pair at a time, we fitted an affine function of
$W(S)$ to the mean losses for the other five. The root mean square
error on the omitted supports was $0.0058$. Replacing $W(S)$ by
$R(S)/k$ gave $0.0603$.

\clearpage
\subsection{An adjacent pair and a small singular value}

Let us first take two sets of $k$ frequencies in the same group, each
containing $0$ and $1$. For one take $k$ consecutive frequencies.
For the other take a Sidon set. At $k=1024$, with the centered phases,
we obtained $x(f)=0.707752$ and $0.999604$, respectively.

\begin{figure}[!ht]
\centering\small
\includegraphics[width=.92\linewidth]{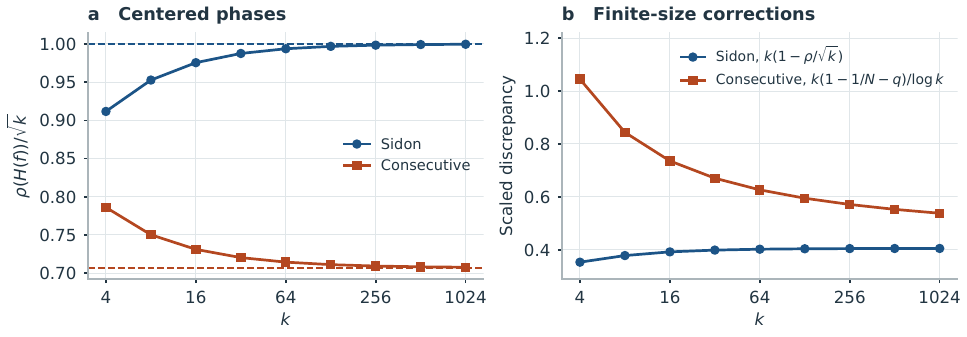}
\caption{The dashed lines in (a) are $1$ and $1/\sqrt2$. To obtain the
Sidon set take the least prime $p\geq k$ and the least odd $M>4p^2$
relatively prime to $2p+1$. Multiply $2pj+(j^2\bmod p)$, $0\leq j<k$,
by $(2p+1)^{-1}$ modulo $M$.}
\label{fig:num-limits}
\end{figure}

How much of the loss on the Sidon set is due to the pair $0,1$?
Keeping just this pair and its reverse gives
$kW(S)\geq2|D_N(1)|^2/N^2$. By \eqref{eq:locations} the resulting
lower bound on $k(1-x(f))$ tends to $4/\pi^2$. At $k=1024$ the
bound was $0.40504$. Using all the differences gave $0.40510$.

Now take the sets $S_N$ of Proposition~\ref{prop:ill}. At $N=252$,
$|S_N|=168$ and $\kappa_2(V_{S_N})\simeq3.85\cdot10^{32}$.
For centered phases $\sigma_{168}(H(f))\simeq1.51\cdot10^{-64}$,
yet $\rho(H(f))/\Fr(f)=\rch(H(f))/\Fr(f)\simeq0.8039$.
Over $96$ random choices of the phases these ratios averaged
$0.7859$ and $1.0002$, respectively.

\begin{figure}[!ht]
\centering\small
\includegraphics[width=.92\linewidth]{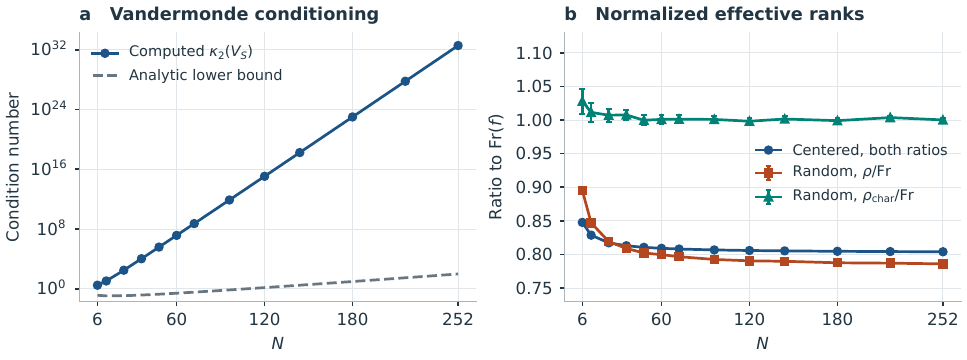}
\caption{We omit the multiples of three from $\{0,\ldots,N-1\}$.
The dashed curve in (a) is the lower bound from
Proposition~\ref{prop:ill}. In (b) the two centered ratios coincide.}
\label{fig:num-conditioning}
\end{figure}

How did we compute a singular value this small? For centered phases
Proposition~\ref{prop:center} gives
$\sigma_k(H(f))=1/(\sqrt M\,\norm{g_S^{-1}}_{\op})$.
After centering the row index we inverted $g_S/N$ in Arb at two
precisions ($186$ and $226$ decimal digits for $N=252$). We computed
the norm of the rescaled inverse in double precision. For the sums
of singular values we used a thin QR factorization of $V_S$ in
\eqref{eq:V}.

\clearpage
\subsection{When does a second translate help?}

Theorem~\ref{thm:cadzow} estimates the error in approximating the
input $y$. If $y=f+\eta$, how much do we gain or lose by using
\eqref{eq:combine} when our object is to recover $f$? We took
$N=48$, $r=4$ and applied one step of Cadzow iteration, the
two-translate approximation, five ordinary steps and Fourier
truncation to the same observations.

For four exponentials with amplitudes $1,0.9,0.8,0.7$ we took
frequencies at random without replacement on the grid, consecutive
frequencies or frequencies spaced $0.37/M$ apart. We also displaced
each random grid frequency by $\pm u/M$, $u$ uniform on $[0.18,0.48]$,
or damped each exponential by $e^{-\gamma t/M}$, $\gamma$ uniform on
$[1,4]$. A sixth family had Fourier magnitudes $j^{-1.15}$,
$1\leq j\leq M$, in random order. All phases were independent and uniform.

\begin{figure}[!ht]
\centering\small
\includegraphics[width=.96\linewidth]{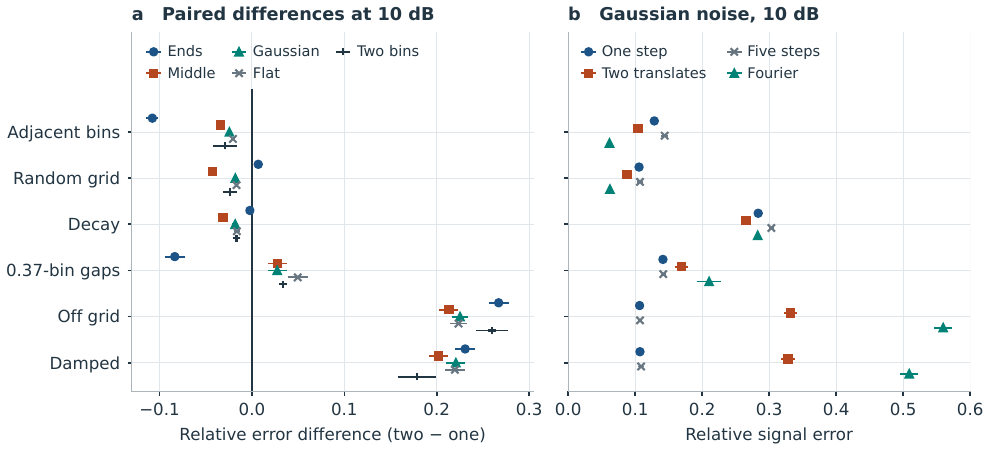}
\caption{Relative errors $\norm{z - f}_2/\norm f_2$ over $96$ trials per family
at $10$ dB ($\norm f_2/\norm\eta_2 = \sqrt{10}$). In (a) we subtracted
the one-step error from the two-translate error on each trial.
We took complex Gaussian noise on all samples, the first and last five
or the middle ten. We also took noise with constant Fourier magnitude
on all frequencies or just two. Panel (b) gives the mean errors for
Gaussian noise on all samples.}
\label{fig:num-cadzow}
\end{figure}

Consider the perturbations at the ends in Figure~\ref{fig:num-cadzow}(a).
For consecutive frequencies the second translate helped in all $ 96 $
trials. The mean signal error fell from $ 0.2124 $ to $ 0.1047 $ and the
mean relative Hankel Frobenius error from $ 0.0671 $ to $ 0.0563 $.
Fourier truncation gave a mean signal error of $ 0.0621 $.

For four random grid frequencies the mean signal error increased
from $ 0.0680 $ to $ 0.0748 $. Did we do any better at the ends?
With $ \norm{f}_{2} = 1 $ the mean squared error summed over the ten end
samples decreased by $ 0.00194 $, while the sum over the interior
increased by $ 0.00295 $.

What happens if we remove the noise altogether? For the displaced
frequencies and the damped exponentials, $ \rank H(f) \leq 4 $ and hence
$ C_{4}(f) = f $. Yet the mean errors of $\wt C_4(f)$ were $0.3191$ and
$0.3133$, respectively.

A cyclic shift can spoil even a single exponential. Take $N=2$ and
$f=(1,a,a^2)$, $0<a<1$. Then $C_1(f)=f$, yet $\det H(T_1 f)=a^3-1<0$.
The shifted matrix has positive trace, so its eigenvalues have distinct
magnitudes. Its rank one truncation is symmetric, hence Hankel in
dimension two. Averaging leaves it unchanged. Since both weights in
\eqref{eq:combine} are positive, $\wt C_1(f)\ne f$.

\clearpage
\endgroup
\section*{Declaration of AI use}
AI tools (OpenAI's ChatGPT and Google's Gemini) were used to
implement the numerical experiments, explore mathematical arguments
and assist with manuscript preparation. The numerical experiments
played an essential role in developing the theory. In particular,
unexpected numerical results drew my attention to the significance
of $W(S)$ in comparing the Fourier ratio and effective rank.
I independently verified the mathematical arguments and assume
full responsibility for the contents of this paper.

\end{document}